\documentclass{amsart}
\usepackage{graphicx} 
\usepackage{amssymb}

\usepackage{amsmath}

\usepackage{subfig}
\usepackage{tikz}
\usetikzlibrary{decorations.pathreplacing}
\usetikzlibrary{positioning,quotes,shapes.multipart}

\usepackage{url}

\usepackage{apptools}

\usepackage{url}

\usepackage{apptools}

\usepackage{graphicx} 
\usepackage[initials]{amsrefs}
\usepackage{amsfonts}
\usepackage{amsthm}
\usepackage{enumitem}
\usepackage{xcolor}

\usepackage{bm, graphicx, hyperref, mathrsfs,indentfirst}
\usepackage{stmaryrd}

\usepackage{todonotes}

\usepackage{comment}

\usepackage{todonotes}

\usepackage{comment} 
\newtheorem{theorem}{Theorem}[section]
\newtheorem{lemma}[theorem]{Lemma}
\newtheorem{corollary}[theorem]{Corollary}

\newtheorem{fact}[theorem]{Fact}

\theoremstyle{definition}
\newtheorem{definition}[theorem]{Definition}

\theoremstyle{remark}

\numberwithin{equation}{section}

\begin{document}
\title[Conjugacy relation on minimal subshifts of finite rank]{The conjugacy relation on minimal subshifts of finite rank is hyperfinite}
\author{Ruiwen Li}
\address{School of Mathematical Sciences and LPMC, Nankai University, Tianjin 300071, P.R. China}
\email{rwli@mail.nankai.edu.cn}
\thanks{The first author acknowledges the partial support of their research by the National Natural Science Foundation of China (NSFC) grant 124B2001.}
\author{Bo Peng}
\address{Department of Mathmatics and Statistics, McGill University. 805 Sherbrooke Street West Montreal, Quebec, Canada, H3A 2K6}
\thanks{The second author's research is partially funded by FRQNT-2008089}
\email{bo.peng3@mail.mcgill.ca}
\thanks{}
\date{\today}
\begin{abstract}
  We prove that the conjugacy relation of minimal subshifts of finite rank is hyperfinite, this partially answers a question of Gao.
\end{abstract}

\maketitle

\section{Introduction}
A central theme of the study of descriptive dynamics is to prove or disprove the existence of a certain type of classification on a class of dynamical systems (see \cite{Surveyforeman} for a complete survey and \cite{NonBorelnessEMPT}, \cite{Kakutaninonborel} for examples). To set up a classification problem in rigorous mathematical language, we need the complexity theory for equivalence relations developed in the last forty years (see \cite{Kechrisbook} and \cite{Gaobook} for details). 
    
    Let $E$ and $F$ be two equivalence relations on standard Borel spaces $X$ and $Y$, respectively. A Borel map $f$ from $X$ to $Y$ is called a \textbf{Borel reduction} from $E$ to $F$, if for any $x_1,x_2\in X$, we have that
   $$
   x_1Ex_2\,\,\mbox{if and only if}\,\,f(x_1)Ff(x_2).
   $$
   We say $E$ is \textbf{Borel reducible} to $F$ if there is a Borel reduction from $E$ to $F$, denoted by $E\leq_B F$. If an equivalence relation $E$ is Borel reducible to $F$, then we regard $F$ as at least as complicated as $E$. When $E$ is Borel reducible to $F$ and $F$ is Borel reducible to $E$, we say $E$ is \textbf{Borel bireducible} with $F$, denoted by $E\sim_B F$.

   An equivalence relation $E$ on a Polish space $X$ could be viewed as a subset of the product space $X^2$. We say $E$ is a \textbf{Borel equivalence relation} if $E$ is a Borel subset of $X^2$. A Borel equivalence relation is \textbf{countable} (or {\bf finite}) if every equivalence class of this relation is a countable (or finite) set (see \cite{JKL}). An equivalence relation is called \textbf{concretely classifiable} if it is Borel reducible to $=_{\mathbb{R}}$, the equality relation on $\mathbb{R}$. A countable Borel equivalence relation is \textbf{hyperfinite} if it is an increasing union of countably many finite Borel equivalence relations.  A \textbf{universal countable Borel equivalence} relation is a countable Borel equivalence relation where all countable Borel equivalence relations are Borel reducible to it. Such an examples was first found by \cite{countbleuniversal}. For more details on the theory of countable equivalence relations, one can refer to \cite{CBERBOOK}.
    
     In general, a \textbf{topological dynamical system} is a pair $(X,f)$, where $X$ is a compact metric space and $f$ is a homeomorphism from $X$ to itself. A topological dynamical system $(X,f)$ is called \textbf{minimal} if it has no nonempty proper subsystems. A \textbf{Cantor system} is a topological dynamical system whose underlying space is a Cantor set. Two topological dynamical systems $(X,f)$ and $(Y,g)$ are {\bf conjugate} if there is a homeomorphism $h: X \rightarrow Y$ with the property that $h\circ f=g\circ h$, where $h$ is called the {\bf conjugacy map}. In this paper, when mentioning the classification on a class of topological dynamical systems, we will mean classify them by the conjugacy relation.

      In the paper we mainly focus on \textbf{subshifts}, in other words, subsystems of the Bernoulli shift $(\mathsf{A}^{\mathbb{Z}},S)$ where $\mathsf{A}$ is a finite alphabet and $S$ denotes the left shift map. Note that an infinite minimal subshift is always a Cantor minimal system and it is well known that the conjugacy relation on subshifts is a countable Borel equivalence relation (see \cite{Hedlund}).

    The (anti-)classification problems on subshifts of $\mathbb{Z}$ or general countable groups are well studied. In \cite{Clemens}, Clemens proved that the conjugacy relation of $\{0,1\}$-subshifts is a universal countable Borel equivalence relation. The conjugacy relation of subshifts with the specification property is shown to be not hyperfinite in \cite{bowens}, addressing an open problem of Rufus Bowen.  In \cite{Simon-Thomaz}, Thomas proved that the conjugacy relation of minimal subshifts is not concretely classifiable. In this paper, a subshift always has the associated group $\mathbb{Z}$ as a group action, actually the concept of a subshift can be generalized to every countable group. Gao, Jackson and Seward \cite{GaoJacksonSeward} generalized Thomas' result to the conjugacy relation on minimal subshifts of all infinite countable groups. Frisch claimed that the conjugacy relation of minimal $\mathbb{Z}^2$ subshifts is not hyperfinite. Recently, Deka and Kwietniak proved that the conjugacy relation of minimal subshifts can not be a universal countable Borel equivalence relation. As an analogue, the conjugacy on subshifts with the specification property is not a universal countable Borel equivalence relation. However, the hyperfiniteness problem for minimal subshifts remains largely open. Some hyperfiniteness results were obtained for subclasses of Toeplitz subshifts (see \cite{GeneralizedOxtoby}, \cite{ST}, \cite{GLPS}, \cite{Kaya_2017}). 

   The \textbf{rank} of a Cantor minimal system is a natural notion in the study of Cantor minimal systems. It captures the number of Kakutani-Rokhlin towers needed to approximate a Cantor minimal system (see \cite{HPS}). All Cantor minimal systems with finite rank are conjugate to a minimal subshift or an odometer. It is routine to check that this process can be done in a Borel way. Thus, it is enough to focus on minimal subshifts of finite rank. Minimal subshifts of finite rank are studied in depth in \cite{DDMP}. Normally, the rank stands for the \textbf{topological rank}. Some similar notions are studied in \cite{GL} and \cite{Espinoza}, when it comes to finiteness, all of the rank concepts are equivalent, see \cite{DDMP} and \cite{GL}. The classification problem for minimal subshifts of finite rank is intended to be simpler than that for general minimal subshifts. For example, a Cantor minimal system has topological rank one if and only if it is an odometer, and it is well known that the conjugacy relation on odometer systems is concretely classifiable. In \cite{GLPS}, it is shown that the conjugacy relation on rank-2 Toeplitz subshifts is not concretely classifiable but hyperfinite. However, the proof uses Toeplitz structures in an essential way. In this paper, we finish the classification problem of Cantor minimal systems of finite rank by showing the following two results:
   \begin{theorem} \label{maintheorem}
       The conjugacy relation on minimal subshifts with finite topological rank is hyperfinite.
   \end{theorem}
   
    As a corollary, we have
   \begin{corollary} \label{maincorollary}
       The conjugacy relation on Cantor minimal systems with finite topological rank is Borel bireducible with $E_0$.
   \end{corollary}

   \medskip
{\it Acknowledgment.} We thank Su Gao, Marcin Sabok and Yiming Sun for their inspiring comments and helpful suggestions on earlier versions of the paper. 

\medskip
{\it AI statement.} AI was only used to help the authors with figures in the paper.

\section{Preliminaries \label{sec:2}}

\subsection{Word combinatorics}

Throughout this paper, when mentioning an interval, we always mean an interval in $\mathbb{Z}$. First, we introduce some notations about words and sequences. If $\mathsf{A}$ is a nonempty finite alphabet, let $\mathsf{A}^*$ be the set of all finite words with the alphabet $\mathsf{A}$, in other words, $\mathsf{A}^*=\mathsf{A}^{<\omega}$. Let $\mathsf{A}^+$ be the set of all nonempty words with the alphabet $\mathsf{A}$, in other words, $\mathsf{A}^+=\mathsf{A}^*\setminus \{\varnothing\}$. For a word $u\in\mathsf{A}^*$, denote the {\bf length} of $u$ by $|u|$. For $n\in\mathbb{N}$, let $\mathsf{A}^n$ be the set of all words in $\mathsf{A}^*$ with the length $n$ and let $\mathsf{A}^{\le n}$ be the set of all words in $\mathsf{A}^*$ with the length at most $n$. For $u\in\mathsf{A}^*$ and $0\le m\le n\le |u|$, denoted by $u[m,n)$ the unique word $v\in \mathsf{A}^*$ satisfying that $|v|=n-m$ and $v(i)=u(m+i)$ for every $0\le i<n-m$. For two words $u$ and $v$ in $\mathsf{A}^*$, the {\bf concatenation} of $u$ and $v$ is the unique word $w\in\mathsf{A}^*$ such that $|w|=|u|+|v|$, $w[0,|u|)=u$ and $w[|u|,|u|+|v|)=v$, denote the concatenation of $u$ and $v$ by $uv$. The general concatenations of more than 2 words are similarly defined and denoted. For $u,v\in\mathsf{A}^*$, we say $u$ is a {\bf prefix} of $v$ if $|v|\ge |u|$ and $v[0,|u|)=u$; we say $u$ is a {\bf suffix} of $v$ if $|v|\ge |u|$ and $v[|v|-|u|,|v|)=u$; we say $u$ is a {\bf subword} of $v$ if $|v|\ge |u|$ and $v[i,i+|u|)=u$ for some $0\le i\le |v|-|u|$.

A {\bf positive infinite sequence} with the alphabet $\mathsf{A}$ is an element in $\mathsf{A}^\mathbb{N}$; a {\bf negative infinite sequence} with the alphabet $\mathsf{A}$ is an element in $\mathsf{A}^{(-\infty,0]}$. For $x\in \mathsf{A}^\mathbb{Z}$ and $n\in \mathbb{Z}$, let $x(n,\infty)$ be the positive infinite sequence $y$ such that $y(i)=x(n+1+i)$ for every $i\in\mathbb{N}$; let $x(-\infty,n)$ be the negative infinite sequence $z$ such that $z(-i)=x(n-1-i)$ for every $i\in\mathbb{N}$. For $x$ in $\mathsf{A}^\mathbb{N}$ or $\mathsf{A}^{(-\infty,0]}$ or $x\in \mathsf{A}^\mathbb{Z}$, and $m\le n$ in the domain of $x$, denoted by $x[m,n)$ the word $u\in \mathsf{A}^*$ such that $|u|=n-m$ and $u(i)=x(m+i)$ for every $0\le i<|u|$. Similarly we define $x(m,n]$, $x[m,n]$ and $x(m,n)$. For $x\in \mathsf{A}^\mathbb{Z}$, $u\in\mathsf{A}^*$ and $k\in\mathbb{Z}$, we say $k$ is an {\bf occurrence} of $u$ in $x$ if $x[k,k+|u|)=u$. If $k_1<k_2\in\mathbb{Z}$ are two occurrences of $u\in\mathsf{A}^*$ in $x\in \mathsf{A}^\mathbb{Z}$, we say $k_1$ and $k_2$ are {\bf consecutive occurrences} of $u$ in $x$ if for every $k_1<k'<k_2$, the position $k'$ is not an occurrence of $u$ in $x$.

For a finite subset $\mathcal{W}$ of $\mathsf{A}^+$ and $x\in\mathsf{A}^{\mathbb{Z}}$, we say $x$ is {\bf factorizable} over $\mathcal{W}$ if $x$ has the form $$x=\cdots u_{-2}u_{-1}u_0u_1\cdots$$ where $u_i\in\mathcal{W}$ for every $i\in\mathbb{Z}$. More precisely, $x$ is factorizable over $\mathcal{W}$ if there is an integer set $\{n_i\}_{i\in\mathbb{Z}}$ with indexs in $\mathbb{Z}$ such that $n_{i+1}>n_i$ and $x[n_i,n_{i+1})\in\mathcal{W}$ for every $i\in\mathbb{Z}$.

\subsection{Minimal subshifts and the conjugacy relation}

We have defined the basic concepts of topological dynamical systems and the conjugacy map. In this part we give more details.

Given a topological dynamical system $(X,f)$, by a {\bf subsystem} we mean a closed subset $A$ of $X$ such that $f(A)=A$. Then a subsystem $A$ of $(X,f)$ can form a new system together with $f\upharpoonright A$. For a topological dynamical system $(X,f)$, trivially we have that $X$ and the empty set are subsystems of $(X,f)$, and we say that $(X,f)$ is {\bf minimal} if it has no nontrivial subsystem.

Let $\mathsf{A}$ be a finite alphabet such that $\mathsf{A}$ has at least 2 distinct elements. The {\bf Bernoulli shift} on $\mathsf{A}$ is the topological dynamical system $(\mathsf{A}^\mathbb{Z},S)$ where $S$ is the left shift action, in other words, $$S(x)(n)=x(n+1)$$ for every $x\in\mathsf{A}^\mathbb{Z}$ and $n\in\mathbb{Z}$. By a {\bf subshift} with the alphabet $\mathsf{A}$ (or an $\mathsf{A}$-subshift), we mean a topological dynamical system $(X,S)$ where $X$ is a subsystem of $(\mathsf{A}^\mathbb{Z},S)$. Sometimes we would omit the left shift action $S$ and abuse the subsystem $X$ to mean the subshift $(X,S)$.

For a subshift $(X,S)$ with the alphabet $\mathsf{A}$, let the {\bf language} of $X$ be the set $$
\mathcal{L}(X)=\{w\in \mathsf{A}^*:\exists x\in X\,\exists a\le b\in \mathbb{Z},\; x[a,b)=w\}.
$$ For a system $(X,f)$ and $x\in X$, the {\bf orbit} of $x$ in $(X,f)$ is the set $\{f^n(x):n\in\mathbb{Z}\}$. Then the next folklore gives some equivalent notions for the minimality of subshifts. 



\begin{fact}\label{folklore}
    Let $(X,S)$ be a subshift with the alphabet $\mathsf{A}$. Then the following are equivalent:
    \begin{enumerate}
        \item[(1)] The subshift $(X,S)$ is minimal;
        \item[(2)] For every $x\in X$, the orbit of $x$ in $(X,S)$ is a dense subset in $X$;
        \item[(3)] For every $u\in\mathcal{L}(X)$, there is $n\in\mathbb{N}$ such that for every $v\in\mathcal{L}(X)$ with the length at least $n$, $u$ is a subword of $v$.
    \end{enumerate}
\end{fact}

In a subshift $(X,S)$, $x\in X$ is $p$-{\bf periodic} if the orbit of $x$ in $(X,S)$ has exactly $p$ elements, and $x$ is {\bf periodic} if $x$ is $p$-periodic for some $p\in\mathbb{N}$. By (2) of the fact, a minimal subshift is finite if and only if it contains a periodic point. For every infinite minimal subshift $(X,S)$, we have that $X$ is homeomorphic to the Cantor set, so $(X,S)$ is a Cantor system.

To study the Borel complexity of the conjugacy relation on minimal subshifts, we need to code the class of minimal subshifts by a Borel set. Without loss of generality, we can always assume that the alphabet is a finite subset of $\mathbb{N}$. For a Polish space $Y$, let $K(Y)$ be the space of compact subsets of the space $Y$ with the Vietoris topology, then $K(Y)$ is also a Polish space (see \cite[Section 4.F]{Kechrisbook}). We can view the class of subshifts as the set of all $X\in K(\mathbb{N}^\mathbb{Z})$ such that $S(X)=X$. By \cite[Theorem 5.7]{Pavlov}, the set of minimal subshifts is a $G_\delta$ subset of $K(\mathbb{N}^\mathbb{Z})$.

For the conjugacy relation on subshifts, the next theorem in \cite{Hedlund} says that every conjugacy map is determined by local information.

\begin{theorem}[Curtis--Hedlund--Lyndon, \cite{Hedlund}]\label{thm:CHL} Let $\mathsf{A}$ be a finite alphabet, let $X, Y\subset \mathsf{A}^\mathbb{Z}$ be subshifts, and let $\varphi\colon X\to Y$ be a conjugacy map from $(X, S)$ to $(Y, S)$. Then there exists $n\in\mathbb{N}$ and a function $C\colon \mathsf{A}^{2n+1}\to \mathsf{A}$ such that for all $x\in X$ and $i\in\mathbb{Z}$, 
$$ \varphi(x)(i)=C(x[i-n, i+n+1)). $$
\end{theorem}

By this Theorem, the conjugacy relation on minimal subshifts is a countable Borel equivalence relation.

\subsection{$\mathcal{S}$-adic subshift}

A general way to construct a subshift is to generate $\mathcal{S}$-adic subshifts by directive sequences. For more details about this part, see \cite{DDMP}, \cite{Espinoza} and \cite{Espinoza_1}.

For two nonempty finite alphabets $\mathsf{A}$ and $\mathsf{B}$, a {\bf morphism} $\sigma$ from $\mathsf{A}^*$ to $\mathsf{B}^*$ is a map such that $\sigma(uv)=\sigma(u)\sigma(v)$ for every $u,v\in\mathsf{A}^*$. In this paper we always assume that for alphabets $\mathsf{A}$ and $\mathsf{B}$ and a morphism $\sigma$ from $\mathsf{A}^*$ to $\mathsf{B}^*$, we have that $\sigma(u)\in\mathsf{B}^+$ when $u\in\mathsf{A}^+$. Note that a morphism $\sigma:\mathsf{A}^*\to\mathsf{B}^*$ is uniquely determined by the values of $\sigma(a)$ where $a\in\mathsf{A}$. We say a morphism $\sigma:\mathsf{A}^*\to\mathsf{B}^*$ is {\bf primitive} if for every $a\in\mathsf{A}$ and $b\in\mathsf{B}$, there is $0\le i< |\sigma(a)|$ such that $\sigma(a)(i)=b$. We say $\sigma:\mathsf{A}^*\to\mathsf{B}^*$ is {\bf proper} if for every $a_1,a_2\in \mathsf{A}$, we have that $\sigma(a_1)(0)=\sigma(a_2)(0)$ and $\sigma(a_1)(|\sigma(a_1)|-1)=\sigma(a_2)(|\sigma(a_2)|-1)$. We say $\sigma:\mathsf{A}^*\to\mathsf{B}^*$ has the {\bf equal length property} if for every $a_1,a_2\in \mathsf{A}$, we have that $|\sigma(a_1)|=|\sigma(a_2)|$.

Given alphabets $(\mathsf{A}_n)_{n\in\mathbb{N}}$ such that for every $n\in\mathbb{N}$, $\mathsf{A}_n$ has at least two distinct elements, a {\bf directive sequence} $\boldsymbol{\sigma}=(\sigma_n:\mathsf{A}^*_{n+1}\to\mathsf{A}^*_n)_{n\in\mathbb{N}}$ is a sequence of morphisms. A directive sequence $\boldsymbol{\sigma}$ is primitive or proper or has the equal length property if $\sigma_n$ is primitive or proper or has the equal length property for every $n\in\mathbb{N}$, respectively. The {\bf alphabet rank} of a directive sequence $\boldsymbol{\sigma}=(\sigma_n:\mathsf{A}_{n+1}\to\mathsf{A}_n)_{n\in\mathbb{N}}$ is defined as:$${\rm AR}(\boldsymbol{\sigma})={\rm lim\, inf}_{n\to\infty}\#\mathsf{A}_n.$$

For a directive sequence $\boldsymbol{\sigma}=(\sigma_n:\mathsf{A}_{n+1}\to\mathsf{A}_n)_{n\in\mathbb{N}}$, let $$\sigma_{[0,N)}=\sigma_0\circ\sigma_1\circ\cdots\circ\sigma_{N-1}$$ for $N\ge 1$. Let $$L(\boldsymbol{\sigma})=\{\sigma_{[0,N)}(a):\;N\ge 1,\,a\in \mathsf{A}_N\}$$ and $$X_{\boldsymbol{\sigma}}=\{x\in\mathsf{A}_0^\mathbb{Z}:\;{\rm for\; every\;} l\in\mathbb{N},\;x[-l,l)\;{\rm is\; a\; subword\; of\; some\;} w\in L(\boldsymbol{\sigma})\}.$$ Then $(X_{\boldsymbol{\sigma}},S)$ is a subshift, we call it the {\bf $\mathcal{S}$-adic subshift} generated by $\boldsymbol{\sigma}$. \\

\noindent {\it Remark}: Generating $\mathcal{S}$-adic subshifts is a very general way to construct a subshift. Every subshift can be generated by a directive sequence. Many crucial properties of a subshift can be reflected by the associated directive sequence. For example, a subshift is minimal if and only if it is generated by a proper, primitive directive sequence; a subshift is Toeplitz if and only if it is generated by a proper, primitive directive sequence with the equal length property; and a minimal subshift has topological rank at most $K$ if and only if it is generated by a proper, primitive directive sequence with the alphabet rank at most $K$, which is one of the bases for this paper and will be explained later.

To end this part we introduce a basic theorem which will be used in our proof.

\begin{theorem}\label{factorizable}
    Let $\boldsymbol{\sigma}=(\sigma_n:\mathsf{A}^*_{n+1}\to\mathsf{A}^*_n)_{n\in\mathbb{N}}$ be a directive sequence and $(X_{\boldsymbol{\sigma}},S)$ be the subshift generated by $\boldsymbol{\sigma}$. Then for every $x\in X_{\boldsymbol{\sigma}}$ and $N\ge1$, $x$ is factorizable over $\{\sigma_{[0,N)}(a)\}_{a\in\mathsf{A}_N}$.
\end{theorem}

A proof of this theorem can be found in \cite[Lemma 4.2]{BSTY}.

\subsection{Kakutani-Rokhlin partition and topological rank}
The concept of the topological rank is defined for every Cantor minimal system. Let $(X,T)$ be a Cantor minimal system,  a \textbf{Kakutani-Rokhlin partition} of $(X,T)$ is a partition of $X$:  
$$
\mathcal{P}=\{T^jB_i:\,1\leq i\leq k,\,\, 0\leq j\leq H_{i}-1,\,\,X=\bigsqcup_{i,j}T^jB_i\}
$$
where $B_i$ is nonempty clopen for every $1\leq i\leq k$. For $1\le i\le k$, we call $\{T^jB_i:0\le j\le H_i-1\}$ a {\bf tower} of the partition $\mathcal{P}$, the clopen set $B_i$ is the \textbf{base} of the tower and $H_i$ is the \textbf{height} of the tower. For the Kakutani-Rokhlin partition $\mathcal{P}$, we call $\bigcup_{1\le i\le k}B_i$ the {\bf base of the Kakutani-Rokhlin partition} $\mathcal{P}$ (see \cite{HPS}). 

A Cantor minimal system $(X,T)$ is said to have \textbf{topological rank} at most $k$ for some $k\in\mathbb{N}^+$ if there exists a sequence of Kakutani-Rokhlin partitions $(\mathcal{P}_n)_{n\in\mathbb{N}}$ of $(X,T)$ with the form
$$
\mathcal{P}_n=\{T^jB_{n,i}: \, 1\leq i\leq k_n,  0\leq j\leq H_{n,i}-1\},
$$

satisfying
\begin{enumerate}
    \item $\forall n\in \mathbb{N}$, we have that $\mathcal{P}_{n+1}$ refines $\mathcal{P}_{n}$, in other words, for every $1\leq i\leq k_{n+1},  0\leq j\leq H_{n+1,i}-1$, there exists $1\leq i'\leq k_{n},  0\leq j'\leq H_{n,i'}-1$ such that $T^{j}B_{n+1,i}\subset T^{j'}B_{n,i'}$.
    \item $\forall n\in \mathbb{N}$, we have that $k_n\leq k$.
    \item For $m>n$, we have that $\bigcup_{1\le i\le k_m}B_{m,i}\subset\bigcup_{1\le i\le k_n}B_{n,i}$.
    \item For every $n\in\mathbb{N}$, $1\leq i\leq k_{n+1}$, and $0\leq j\leq H_{n+1,i}-1$, the diameter of $T^jB_{n,i}$ is at most $2^{-n}$, the diameter of the base $\bigcup_{1\le i\le k_n}B_{n,i}$ of $\mathcal{P}_n$ is at most $2^{-n}$.
\end{enumerate}

\vskip 12pt

\noindent{\it Remark:} The initial definition of the topological rank is by Bratteli-Vershik diagrams. Every Cantor minimal system is conjugate to a Bratteli-Vershik system, and the topological rank of a Cantor minimal system $(X,T)$ is the minimum of the rank of Bratteli-Vershik diagrams generating a system conjugate to $(X,T)$. From the viewpoint of Bratteli-Vershik diagrams, one can see why the topological rank is a meaningful rank definition for minimal Cantor systems. Our definition for the topological rank is an alternative equivalent definition. One can see \cite{HPS} and \cite{finiterankdefinition} for more details.

A Cantor minimal system $(X,T)$ has {\bf finite topological rank} if it has topological rank at most $k$ for some $k\in\mathbb{N}^+$. The next two theorems show the connection of the topological rank and $\mathcal{S}$-adic subshifts.

\begin{theorem}[Downarowicz--Maass, \cite{DM}]
    Every Cantor minimal system with finite topological rank is conjugate to either a subshift or an odometer.
\end{theorem}

For the subshift case, actually we can always assume that the subshift has the alphabet $\{0,1\}$, see \cite{GL}.

\begin{theorem}[Donoso--Durand--Maass--Petite, \cite{DDMP}]\label{AR}
    For a minimal subshift $(X,S)$ and $k\in\mathbb{N}^+$, $(X,S)$ has the topological rank at most $k$ if and only if $(X,S)$ is generated by a proper, primitive directive sequence with the alphabet rank at most $k$.
\end{theorem}

By \cite{GL}, the class of all minimal subshifts with finite topological rank is a Borel subset of $K(\mathbb{N}^\mathbb{Z})$. 

\subsection{Hyperfinite equivalence relations}
   The following two equivalence relations will be used in the proof of hyperfiniteness.  The equivalence relation $E_0$ is defined on $\{0,1\}^{\mathbb{N}}$, two elements $x,y\in \{0,1\}^{\mathbb{N}}$ are $E_0$-equivalent if $$\exists n\in \mathbb{N}\,\forall m\ge n\;x(m)=y(m).$$ The relation $E_0$ is a hyperfinite equivalence relation. A countable Borel equivalence is hyperfinite if and only if it is Borel reducible to $E_0$ (see \cite[Chapter 6]{Gaobook}).
   
   Similar to $E_0$, we can define $E_1(X)$ on $X^\mathbb{N}$ where $X$ is an uncountable Polish space. For any uncountable Polish space $X$, two elements $x,y\in X^{\mathbb{N}}$ are $E_1(X)$-equivalent if $$\exists n\in \mathbb{N}\,\forall m\ge n\;x(m)=y(m).$$ Note that $E_1(X)$ is not a countable equivalence relation. We will use the following theorem in our proof:

   \begin{theorem}
       [Dougherty--Jackson--Kechris, \cite{countbleuniversal}]\label{E_1}
       For a countable Borel equivalence relation $E$ and an uncountable Polish space $X$, the relation $E$ is hyperfinite if and only if $E$ is Borel reducible to $E_1(X)$.
   \end{theorem}


\section{Subshifts with finitely many asymptotic tails}

In this section and the next section, we only consider infinite minimal subshifts. Recall that for a minimal $\{0,1\}$-subshift $(X,S)$, the language of $X$ is the set

$$\mathcal{L}(X)=\{w\in \{0,1\}^*:\exists x\in X\,\exists a\le b\in \mathbb{Z},\; x[a,b)=w\}.$$

For a minimal subshift $(X,S)$ with the alphabet $\{0,1\}$, a positive infinite sequence $x\in\{0,1\}^\mathbb{N}$ is a {\bf right-asymptotic tail} for $X$ if there are  $y_0,y_1\in X$ with the property that $y_0(0,\infty)=y_1(0,\infty)=x$, $y_0(0)=0$ and $y_1(0)=1$. For a negative infinite sequence $x'\in \{0,1\}^{(-\infty,0]}$, $x'$ is a {\bf left-asymptotic tail} for $X$ if there are $y'_0,y'_1\in X$ such that $y'_0(-\infty,0)=y_1'(-\infty,0)=x'$, $y'_0(0)=0$ and $y'_1(0)=1$.

\begin{figure}[htbp]
  \centering
  \begin{tikzpicture}
    \draw (-4,0.42) -- node[above] {$y_0$} (-1.4,0.42)
      .. controls (-0.7,0.42) and (-0.35,0.22) .. (0,0);
    \draw (-4,-0.42) -- node[below] {$y_1$} (-1.4,-0.42)
      .. controls (-0.7,-0.42) and (-0.35,-0.22) .. (0,0);
    \draw (0,0) -- (3.2,0);
    \draw[decorate, decoration={brace,mirror,amplitude=4pt}]
      (0,-0.1) -- node[midway,below=5pt] {$x$} (3.2,-0.1);
  \end{tikzpicture}
  \caption{A right-asymptotic tail $x$.}
\end{figure}
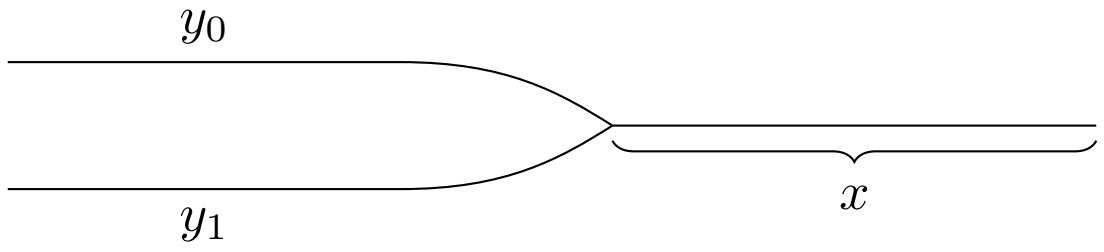

In our proof, we will use the finiteness of the topological rank by the next theorem. Here "$\#$" means the cardinality of a set.

\begin{theorem}\!\!\mbox{{\rm (Espinoza-Maass, \cite[Theorem 1.2]{Espinoza})}}\label{EM}
 Let $\mathcal{W} \subset \mathsf{A}^+$ and define $\langle \mathcal{W}\rangle :={\rm min}_{w\in\mathcal{W}} |w|$. Then, there exists $B \subset \mathsf{A}^{\langle\mathcal{W}\rangle}$ with $\#B \le 122(\#W)^7$ such that: if
$x,x'\in \mathsf{A}^\mathbb{Z}$ are factorizable over $W$, $x(-\infty,0) = x'(-\infty,0)$ and $x(0)\ne x'(0)$, then $x[-\langle\mathcal{W}\rangle,0)\in B$.
\end{theorem}

\noindent{\it Remark.}\quad By a symmetric version of the proof for this lemma, we can get $B' \subset \mathsf{A}^{\langle\mathcal{W}\rangle}$ with $\#B' \le 122(\#W)^7$ such that: if
$x,x'\in \mathsf{A}^\mathbb{Z}$ are factorizable over $W$, $x(0,\infty) = x'(0,\infty)$ and $x(0)\ne x'(0)$, then $x(0,\langle\mathcal{W}\rangle]\in B'$.

\begin{lemma}\label{finite}
Let $X\subset \{0,1\}^{\mathbb{Z}}$ be a minimal subshift with the topological rank $K$, then $(X,S)$ has at most $122K^7$ right-asymptotic tails and at most $122K^7$ left-asymptotic tails.
\end{lemma}

\begin{proof}
By Theorem \ref{AR}, there is a proper, primitive directive sequence $\boldsymbol{\sigma}=(\sigma_n:\mathsf{A}^*_{n+1}\to\mathsf{A}^*_n)_{n\in\mathbb{N}}$ generating $X$, where $\boldsymbol{\sigma}$ has the alphabet rank at most $K$ and $\mathsf{A}_0=\{0,1\}$. Let $n_i$ be the minimal integer of the set $\{|\sigma_{[0,i)}(a)|\}_{a\in \mathsf{A}_i}$ for $i\ge1$. Since $\boldsymbol{\sigma}$ is primitive, and $\#\mathsf{A}_n\ge 2$ for every $n\in\mathbb{N}$ by the definition of a directive sequence, we have that $(n_i)_{i\ge1}$ is a strictly increasing integer sequence. 

If $(X,S)$ has more than $122K^7$ left-asymptotic tails, take $m> 122K^7$ and pairwise distinct left-asymptotic tails $\{x_j\}_{1\le j\le m}$ for $X$. Then there is $i_0\in\mathbb{N}$ such that for every $i\ge i_0$ and $1\le j_1\ne j_2\le m$, we have that $x_{j_1}[-n_i+1,0]\ne x_{j_2}[-n_i+1,0]$. The directive sequence $\boldsymbol{\sigma}$ has the alphabet rank at most $K$, then there is $i\ge i_0$ such that $\#\mathsf{A}_{i}\le K$ by the definition of the alphabet rank.

 For every $1\le j\le m$, there are $y^0_j,y^1_j\in X$ such that $y^k_j(-\infty,0)=x_j$ and $y^k_j(0)=k$ for $k=0,1$. The directive sequence $\boldsymbol{\sigma}$ generates $X$, so every $y\in X$ is factorizable over $\{\sigma_{[0,i)}(a)\}_{a\in \mathsf{A}_i}$ by Theorem \ref{factorizable}. By Theorem \ref{EM}, there is $B\subset\{0,1\}^{n_i}$ such that $\# B\le 122 K^7$ and $x_j[-n_i+1,0]=y^0_j[-n_i,0)$ is an element of $B$ for every $1\le j\le m$. By the assumptions that $m> 122K^7$ and that for $1\le j_1\ne j_2\le m$, $x_{j_1}[-n_i+1,0]\ne x_{j_2}[-n_i+1,0]$, we get a contradiction.

So $(X,S)$ has at most $122K^7$ left-asymptotic tails. Similarly, $(X,S)$ has at most $122K^7$ right-asymptotic tails by the remark after Theorem \ref{EM}.
\end{proof}

Let ${\mathtt A}_{F}$ be the class of all minimal subshifts $(X,S)$ with the alphabet $\{0,1\}$ such that $X$ has finitely many right-asymptotic tails and finitely many left-asymptotic tails. By Lemma \ref{finite}, the class of all $\{0,1\}$-minimal subshifts with finite topological rank is a subclass of ${\mathtt A}_{F}$. 

We will talk about the classification problem on $\mathtt{A}_F$. The next lemma shows that ${\mathtt A}_{F}$ is a Borel set.

Given a minimal $\{0,1\}$-subshift $(X,S)$, we say a word $w\in\{0,1\}^*$ is a {\bf right-asymptotic word} for $X$ if for every $m'\in \mathbb{N}^+$, we can find a word $v$ with the length $m'$ such that $0wv\in \mathcal{L}(X)$ and $1wv\in \mathcal{L}(X)$. Similarly, a word $w\in\{0,1\}^*$ is a {\bf left-asymptotic word} for $X$ if for every $m'\in \mathbb{N}^+$, we can find a word $v$ with the length $m'$ such that $vw0\in \mathcal{L}(X)$ and $vw1\in \mathcal{L}(X)$.

\begin{figure}[htbp]
  \centering
  \begin{tikzpicture}[decoration={brace,mirror,amplitude=4pt}]
    \draw (-0.55,0.35) node[left] {$0$} -- (0,0);
    \draw (-0.55,-0.35) node[left] {$1$} -- (0,0);
    \draw (0,0) -- (8.7,0);
    \draw[decorate] (0,-0.1) -- node[midway,below=5pt] {$u$} (2.1,-0.1);
    \draw[decorate] (2.1,-0.1) -- node[midway,below=5pt] {$v$ with the arbitrarily large length} (8.7,-0.1);
  \end{tikzpicture}
  \caption{A right-asymptotic word $u$.}
\end{figure}
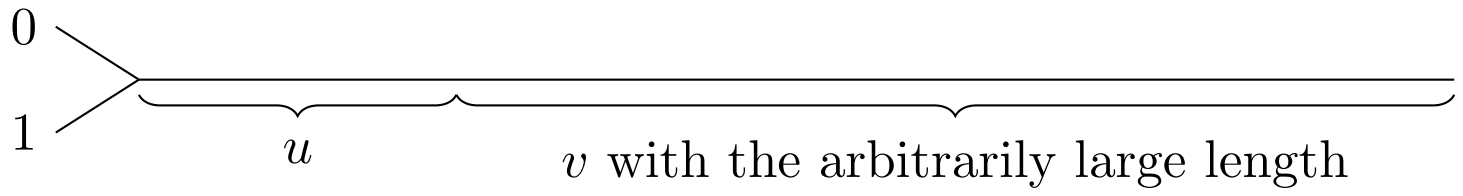

\begin{lemma}\label{Borel}
For a minimal $\{0,1\}$-subshift $(X,S)$, the following conditions are equivalent
\begin{enumerate}
    \item $(X,S)$ has finitely many right-asymptotic tails.
    \item There exists an integer $N\in\mathbb{N}$, for every $m\in \mathbb{N}^+$, there are at most $N$ right-asymptotic words for $X$ with the length $m$.
\end{enumerate}
     
\end{lemma}

\begin{proof}
"$(2)\Rightarrow(1)$" We prove by contradiction, suppose that $(X,S)$ has infinitely many right-asymptotic tails. Take $N+1$ pairwise distinct right-asymptotic tails $\{x_j\}_{1\le j\le N+1}$ for $X$ and $m>0$ such that $x_{j_1}[0,m)\ne x_{j_2}[0,m)$ for every $1\le j_1\ne j_2\le N+1$. For every $m'\ge0$ and $1\le j\le N+1$, since $x_j$ is right-asymptotic for $X$, $0x_j[0,m)x_j[m,m+m')$ and $1x_j[0,m)x_j[m,m+m')$ are in $\mathcal{L}(X)$. Then we find $N+1$ pairwise distinct right-asymptotic words $\{x_j[0,m)\}_{1\le j\le N+1}$ for $X$, all of those words have the length $m$, contradicting the assumption for $N$ in (2). 

"$(1)\Rightarrow(2)$" If there are $N$ right-asymptotic tails for $X$, we show that the integer $N$ works for the statement in (2). For $m>0$, suppose there are $N+1$ pairwise distinct right-asymptotic words $\{w_j\}_{1\le j\le N+1}$ for $X$ with the length $m$. By the definition of a right-asymptotic word, for $1\le j\le N+1$ and $m'\ge0$, we can take $y_{j,m',0}, y_{j,m',1}\in X$ such that $y_{j,m',i}[0,m]=iw_j$ and $y_{j,m',0}[m+1,m+m']=y_{j,m',1}[m+1,m+m']$ where $i=0,1$. By the compactness of $X$, we can take a subsequence $(m'_k)$ of the natural number sequence such that $(y_{j,m'_k,i})_{k\in\mathbb{N}}$ converges for both $i=0$ and $i=1$, denote the limits of them by $y_{j,0}$ and $y_{j,1}$, respectively. For every $i=0,1$ and $k\in\mathbb{N}$, we have that $y_{j,m'_k,i}[0,m]=iw_j$. Then for the limit we also have that $y_{j,i}[0,m]=iw_j$. For every $i=0,1$ and $k\in\mathbb{N}$, we have that $y_{j,m'_k,0}(0,m+m'_k]=y_{j,m'_k,1}(0,m+m'_k]$. Then when $k$ goes to infinity, we have that $y_{j,0}(0,\infty)=y_{j,1}(0,\infty)$. By the definition of a right-asymptotic tail, $\{y_{j,0}(0,\infty)\}_{1\le j\le N+1}$ is a set of $N+1$ pairwise distinct right-asymptotic tails for $X$, a contradiction.
\end{proof}

Lemma \ref{Borel} shows that the collection of minimal subshifts with finitely many right-asymptotic tails is Borel. Similarly, the collection of minimal subshifts with finitely many left-asymptotic tails is Borel. In conclusion, the set ${\mathtt A}_{F}$ is Borel.

\section{Proof of the main theorem\label{sec:3}}
Now we are ready to prove the main theorem. 
\begin{definition}
    For an infinite minimal $\{0,1\}$-subshift $(X,S)$, define
    $$
    \mathcal{B}(X)=\{w\in \mathcal{L}(X) \mid\,0w, 1w, w0, w1\in \mathcal{L}(X)\}.
    $$
\end{definition}
 
 We first show that $\mathcal{B}(X)$ is infinite for every infinite minimal $\{0,1\}$-subshift $(X,S)$. 

\begin{theorem}\label{lemma1}
For every infinite minimal $\{0,1\}$-subshift $(X,S)$ and $n>0$, there is $u\in\mathcal{B}(X)$ such that $|u|\ge n$.
\end{theorem}

\begin{proof}
Fix $n>0$. Take $x\in X$ and let $w=x[0,n)$. Note that $(X,S)$ is minimal, by (3) of Fact \ref{folklore}, there is $N\in\mathbb{N}$ such that $w$ is a subword of $x[n+1,n+N)$. Thus, there exists $m>n$ such that $x[m,m+n)=w$.

\noindent{\bf Claim}: There is $t\ge 0$ such that $x(t)\ne x(m+t)$. 

\begin{proof}
    Otherwise, suppose that for every $t\ge0$, we always have that $x(t)=x(m+t)$, then the sequence $(S^{km}(x))_{k\in\mathbb{N}}$ converges. Denote the limit of $(S^{km}(x))_{k\in\mathbb{N}}$ by $y$, then we have that $y\in X$ and $y(t)=y(m+t)$ for every $t\in\mathbb{Z}$. However, $(X,S)$ is an infinite minimal subshift, we get a contradiction.
\end{proof}

 By the Claim, we can take the least natural number $t_0\ge 0$ such that $x(t_0)\ne x(t_0+m)$. Since $x[0,n)=x[m,m+n)=w$, we have that $t_0\ge n$. Similarly, we have that there is the least natural number $t_1$ such that $x(-t_1)\ne x(-t_1+m)$. Let $u=x[-t_1+1,t_0)$, by the construction of $t_0,t_1$, we also have that $u=x[-t_1+1+m,t_0+m)$. By $x(-t_1)\ne x(-t_1+m)$ and $x(t_0)\ne x(t_0+m)$, we get that $u\in\mathcal{B}(X)$. By $t_1\ge1$ and $t_0\ge n$, we have that $|u|\ge n$. This ends the proof.
\end{proof}

Before we start the technical part of the proof, we give some intuitive ideas of how the proof works. Suppose $f$ is a conjugacy map from a minimal $\{0,1\}$-subshift $(X,S)$ to a minimal $\{0,1\}$-subshift $(Y,S)$. By Theorem \ref{thm:CHL}, fix a block code $C_f$ whose width is $d_f$ (in other words, $C_f:\{0,1\}^{2d_f+1}\to\{0,1\}$). Our strategy is to associate a word $u\in \mathcal{B}(X)$ uniquely to a word $v\in \mathcal{B}(Y)$ by the conjugacy map $f$ when $|u|$ is large enough { (like the following figure, the precise construction of $v$ will be presented in the proof later)},  and this association would finally induce a Borel reduction in our proof. However, if for every $N\in\mathbb{N}$ we have $u\in \mathcal{B}(X)$ and nonempty $w_1,w_2\in\{0,1\}^*$ such that $|u|\ge N$, $|w_1|,|w_2|\le d_f$ and $w_1uw_2\in \mathcal{B}(X)$, then the association is not a bijection and our intuition of the reduction doesn't work. As a result, we need to define a subset $\mathcal{C}(X)$ of $\mathcal{B}(X)$ to avoid this phenomenon when $X\in\mathtt{A}_F$. The next two technical lemmas are devoted to $\mathcal{C}(X)$.

\begin{figure}[htbp]
  \centering
  \begin{tikzpicture}[font=\small, decoration={brace,amplitude=3pt}]
    \draw (-0.8,1.5) -- (7.9,1.5) node[right] (x) {$x$};
    \draw (-0.8,0)   -- (7.9,0)   node[right] (y) {$y$};
    \draw[->] (x.south) -- node[right] {$f$} (y.north);

    \foreach \shiftx/\pos/\word in {0/k/k,4.4/{k'}/u} {
      \begin{scope}[xshift=\shiftx cm]
        \draw (0,1.5) node[above left] {$\pos$}
          -- (0.45,0) node[above left] {$\pos+d_f$};
        \draw (2.1,1.5) node[above right] {$\pos+|u|$}
          -- (1.65,0) node[above right] {$\pos+|u|-d_f$};

        \draw[decorate] (0,1.6)
          -- node[above=4pt] {$u$} (2.1,1.6);
        \draw[decorate,decoration={brace,mirror,amplitude=3pt}]
          (0.1,-0.1) -- node[below=4pt] {$v$} (2,-0.1);
      \end{scope}
    }
  \end{tikzpicture}
  \caption{An explanation of the intuition}
\end{figure}
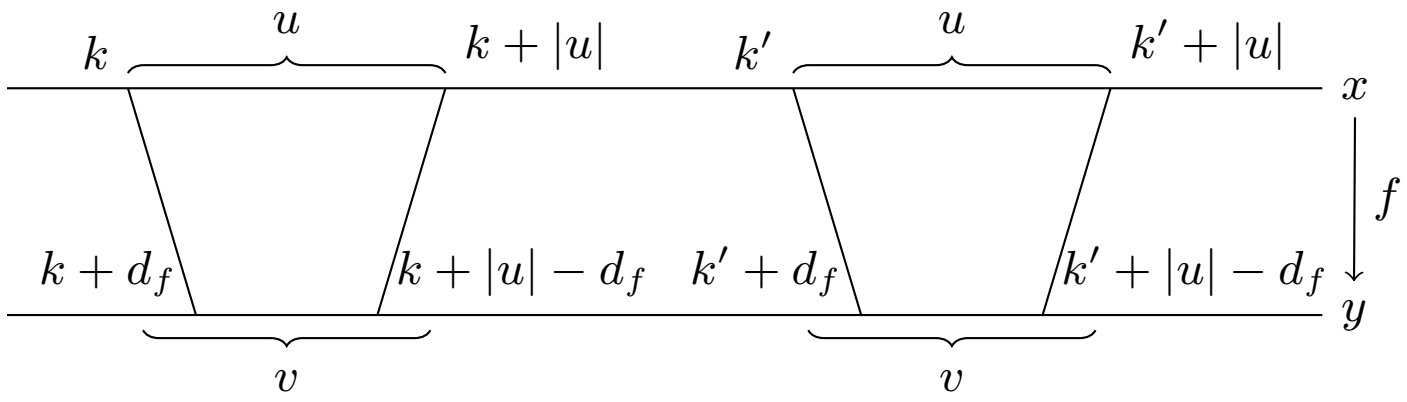

\begin{definition}\label{LT}
For a minimal $\{0,1\}$-subshift $(X,S)$, let $\mathscr{R}_X$ be the set of all non-empty words $u\in \{0,1\}^*$ such that for every $n\in\mathbb{N}$ there exists $w\in \{0,1\}^n$ such that $0uw$, $1uw$, $0w$ and $1w$ are all in $\mathcal{L}(X)$. Let $\mathscr{L}_X$ be the set of all non-empty words $v\in \{0,1\}^*$ such that for every $n\in\mathbb{N}$ there exists $w\in \{0,1\}^n$ such that $wv0$, $wv1$, $w0$ and $w1$ are all in $\mathcal{L}(X)$. 
\end{definition}

\begin{figure}[htbp]
  \centering
  \begin{tikzpicture}[decoration={brace,amplitude=3pt,raise=2pt}]
     \draw (-0.45,1.35) node[left] {$0$} -- (0,1) -- (1.3,0) -- (7.2,0);
    \draw (-0.45,0.65) node[left] {$1$} -- (0,1);
    \draw (0.85,-0.35) node[below left] {$1-u(|u|-1)$} -- (1.3,0);

    \draw[decorate] (0,1) -- node[midway,above right=4pt] {$u$} (1.3,0);
    \draw[decorate] (1.3,0) -- node[midway,above=5pt] {$w$ with the arbitrarily large length} (7.2,0);
  \end{tikzpicture}
  \caption{A word $u\in\mathscr{R}(X)$.}
\end{figure}
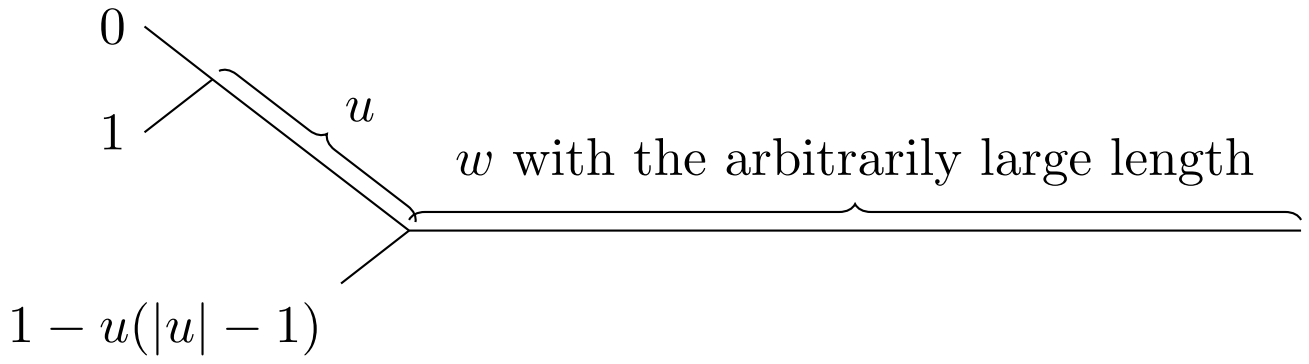

The next lemma is a basic part of the proof.

\begin{lemma}\label{main}
For $(X,S)\in {\mathtt A}_{F}$, the sets $\mathscr{R}_X$ and $\mathscr{L}_X$ are finite.
\end{lemma}

\begin{proof}
We will show that $\mathscr{R}_X$ is finite, the finiteness of $\mathscr{L}_X$ is similar to prove.

For $u\in \mathscr{R}_X$ and $n\in\mathbb{N}$, take $w\in \{0,1\}^n$ such that $0uw$, $1uw$, $0w$ and $1w$ are all in $\mathcal{L}(X)$. Then we have $x_{i,n}\in X$ where $1\le i\le4$ such that $x_{1,n}[0, |u|+|w|]=0uw$, $x_{2,n}[0, |u|+|w|]=1uw$, $x_{3,n}[0, |w|]=0w$ and $x_{4,n}[0, |w|]=1w$. Take a subsequence $(n_k)_{k\in\mathbb{N}}$ of natural numbers such that $(x_{i,n_k})_{k\in\mathbb{N}}$ converges for every $1\le i\le4$, denote the limit by $x_i$, respectively.

For every $k'\ge k\in\mathbb{N}$, we have that $x_{3,n_{k'}}(0,n_k]=x_{4,n_{k'}}(0,n_k]$, then for the limit we have that $x_3(0,n_k]=x_4(0,n_k]$. By the arbitrariness of $k$ we have that $x_3(0,\infty)=x_4(0,\infty)$. Since for every $k\in\mathbb{N}$, $x_{3,n_k}(0)=0$ and $x_{4,n_k}(0)=1$, we have that $x_3(0)=0$ and $x_4(0)=1$. Then by the definition, the sequence $x_3(0,\infty)=x_4(0,\infty)$ is a right-asymptotic tail for $X$. By a similar argument we get that $x_1(0,\infty)=x_2(0,\infty)$ and that $x_1(0,\infty)$ is a right-asymptotic tail for $X$. For every $k\in\mathbb{N}$, we have that $x_{1,n_k}(0,|u|]=x_{2,n_k}(0,|u|]=u$, then for the limit, $x_{1}(0,|u|]=x_{2}(0,|u|]=u$. For every $k'\ge k\in\mathbb{N}$, we have that $x_{3,n_{k'}}(0,n_k]=x_{1,n_{k'}}(|u|,|u|+n_k]$, then for the limit we have that $x_3(0,n_k]=x_1(|u|,|u|+n_k]$. By the arbitrariness of $k$ we have that $x_3(0,\infty)=x_1(|u|,\infty)$.

In summary $x_1(0,\infty)$ and $x_3(0,\infty)$ are right-asymptotic tails for $X$, $x_1(0,|u|]=u$ and $x_1(|u|,\infty)=x_3(0,\infty)$. We can uniquely determine the word $u$ by the ordered pair $(x_1(0,\infty), x_3(0,\infty))$. For this, we just need to verify the following claim.

\vskip 12pt

\noindent{\bf Claim}: The length of $u$ is the unique natural number $m$ such that  $x_1(m,\infty)=x_3(0,\infty)$.

\begin{proof}
Otherwise, suppose there is another natural number $m'\ne |u|$ such that $x_1(m',\infty)=x_3(0,\infty)$. Without loss of generality, assume that $m'<|u|$. Let $p=|u|-m'$. Then for every $N>|u|+m'$, we have that $$x_1(N)=x_3(N-m')=x_1(N-m'+|u|)=x_1(N+p).$$ This means that
$S^{kp}(x_1)$ converges to a $p$-periodic point $y$ such that $y\in X$. However, the subshift $X$ is an infinite minimal subshift, then we get a contradiction.
\end{proof}

As a result, for every $u\in\mathscr{R}_X$, there are right-asymptotic tails $y_1^u,y_2^u$ for $X$ such that $y_1^u[0,|u|)=u$ and $y_1^u[|u|,\infty)=y_2^u$. By the Claim, for distinct words $u\ne v$ in $\mathscr{R}_X$, we have that $(y_1^u,y_2^u)\ne (y_1^v,y_2^v)$. Since $(X,S)\in {\mathtt A}_{F}$, the set $$\{(y_1,y_2):\, y_1\; {\rm and}\;y_2\; \text{are right-asymptotic tails for}\; X\}$$ is finite. The map that sends $u\in\mathscr{R}_X$ to $(y_1^u,y_2^u)$ is an injection, so we get that $\mathscr{R}_X$ is finite.
\end{proof}

For $(X,S)\in {\mathtt A}_{F}$, let 
\begin{equation}\label{M_X}
M_X={\rm max}\{|u|:u\in \mathscr{R}_X\;or\;u\in \mathscr{L}_X\}.
\end{equation}

\begin{lemma}\label{center}
For every $(X,S)\in{\mathtt A}_{F}$ and $n>0$, there is $m>0$ such that for every $w_1, w_2\in\mathcal{B}(X)$, if $|w_1|,|w_2|\ge m$ and there are $u_1,u_2\in\{0,1\}^*$ such that $u_1w_2u_2=w_1$, then either $|u_1|\le M_X$ or $|u_1|>n$, either $|u_2|\le M_X$ or $|u_2|>n$.
\end{lemma}

\begin{proof}
    When $n\le M_X$, the statement of the lemma is trivial. We prove the nontrivial case by contradiction. Suppose there is $n>M_X$ such that for every $m>0$ one can take $w_{1,m}, w_{2,m}\in\mathcal{B}(X)$, $|w_{1,m}|,|w_{2,m}|\ge m$ and $w_{1,m}=u_{1,m}w_{2,m}u_{2,m}$, where $M_X<|u_{1,m}|\le n$ or $M_X<|u_{2,m}|\le n$.

    Without loss of generality, assume that for infinitely many natural numbers $m>0$, we have that $M_X<|u_{1,m}|\le n$. In $\{0,1\}^*$, there are only finitely many words with the length at most $n$. We can take $u\in\{0,1\}^*$ such that for infinitely many natural numbers $m$, $u=u_{1,m}$. Let $D=\{m\ge 0:u=u_{1,m}\}$, then $D$ is an infinite subset of $\mathbb{N}$. By the assumption of $w_{1,m}$ and $w_{2,m}$, for every $m\in D$, $uw_{2,m}$ is a prefix of $w_{1,m}$. Since $w_{1,m}\in\mathcal{B}(X)$, we have that $0w_{1,m},1w_{1,m}\in \mathcal{L}(X)$, then $0uw_{2,m},1uw_{2,m}\in \mathcal{L}(X)$. By the assumption that $w_{2,m}\in\mathcal{B}(X)$, $0w_{2,m},1w_{2,m}\in\mathcal{L}(X)$. By Definition \ref{LT}, $u\in \mathscr{R}_X$. However, we have that $|u|>M_X$ by the assumption, contradicting (\ref{M_X}).

    By the contradiction we see the lemma is true.
\end{proof}

\begin{definition}\label{CX}
    For $(X,S)\in {\mathtt A}_{F}$, let $\mathcal{C}(X)$ be the set of all words $u\in \mathcal{B}(X)$ such that there are no $v\in \mathcal{B}(X)$ and $w_1, w_2\in\{0,1\}^{\le M_X}$ satisfying $u=w_1vw_2$, where either $w_1$ or $w_2$ is nonempty. 
\end{definition}

Note that the definition of $\mathcal{C}(X)$ depends on Lemma \ref{main} and (\ref{M_X}), so $\mathcal{C}(X)$ can only be defined for $X\in \mathtt{A}_F$. Similar to the $\mathcal{B}(X)$ case, the next lemma guarantees that $\mathcal{C}(X)$ is infinite.

\begin{lemma}\label{Infinite CX}
   For every $(X,S)\in{\mathtt A}_{F}$, there is $N>0$ such that for every $u\in\mathcal{B}(X)$ with the length at least $N$, there are $w_1,w_2\in\{0,1\}^{\le M_X}$ and $u'\in \mathcal{C}(X)$, $u=w_1u'w_2$. In particular, for every $n>0$, there is $u\in\mathcal{C}(X)$ such that $|u|\ge n$. 
\end{lemma}

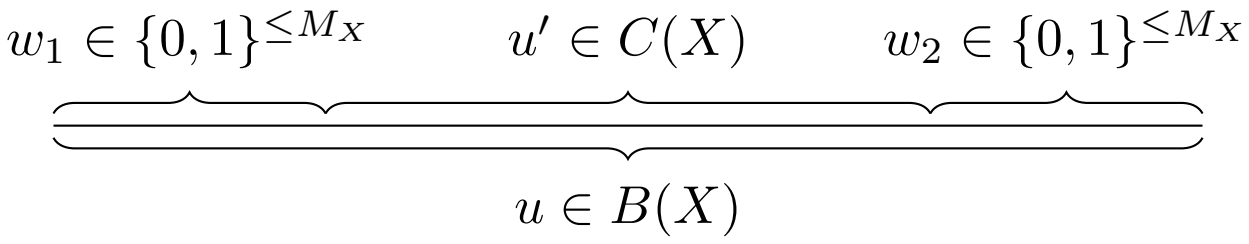
\begin{figure}[htbp]
  \centering
  \begin{tikzpicture}[decoration={brace,amplitude=4pt}]
    \draw (0,0) -- (7.6,0);

    \draw[decorate] (0,0.08) -- node[above=5pt]
      {$w_1\in\{0,1\}^{\le M_X}$} (1.8,0.08);
    \draw[decorate] (1.8,0.08) -- node[above=5pt]
      {$u'\in C(X)$} (5.8,0.08);
    \draw[decorate] (5.8,0.08) -- node[above=5pt]
      {$w_2\in\{0,1\}^{\le M_X}$} (7.6,0.08);

    \draw[decorate] (7.6,-0.08) -- node[below=5pt]
      {$u\in B(X)$} (0,-0.08);
  \end{tikzpicture}
  \caption{The intuition of the lemma}
\end{figure}

\begin{proof}
    By Lemma \ref{center}, let $m>0$ be such that for $w_1, w_2\in\mathcal{B}(X)$, if $|w_1|,|w_2|\ge m$ and there are $u_1,u_2\in\{0,1\}^*$ such that $u_1w_2u_2=w_1$, then either $|u_1|\le M_X$ or $|u_1|>6M_X$, either $|u_2|\le M_X$ or $|u_2|>6M_X$. By Theorem \ref{lemma1}, we can take a word $u\in \mathcal{B}(X)$ such that $|u|>m+6M_X$.

    Let $u_0=u$. If we have defined $u_i$ for $i\ge 0$ such that $|u_i|> m$, and if $u_i\notin \mathcal{C}(X)$, take $u_{i+1}\in \mathcal{B}(X)$ such that there are $w_{1,i}, w_{2,i}\in\{0,1\}^{\le M_X}$ satisfying $w_{1,i}u_{i+1}w_{2,i}=u_i$, either $w_{1,i}$ or $w_{2,i}$ is nonempty.

    Then we get a finite sequence of words $u_0,\cdots,u_k$ such that either $|u_k|> m$ and $u_k\in\mathcal{C}(X)$ or $|u_k|\le m$.\\ 

    \noindent {\bf Claim}: The case $|u_k|\le m$ never happens.

    \begin{proof}
        Otherwise, suppose that $|u_k|\le m$. By the construction of $u_0,\cdots,u_k$, we have that 
        \begin{equation}\label{form}
             u_0=w_{1,0}w_{1,1}\cdots w_{1,j-1}u_jw_{2,j-1}w_{2,j-2}\cdots w_{2,0} 
        \end{equation}
       where $1\le j\le k$. Since $|u_0|>m+6M_X$ and $|u_k|\le m$, without loss of generality we can assume that $|w_{1,0}w_{1,1}\cdots w_{1,k-1}|> 3M_X$. For every $0\le i\le k-1$, we have that $|w_{1,i}|\le M_X$, so there is $0<i<k-1$ such that $M_X<|w_{1,0}w_{1,1}\cdots w_{1,i}|\le 2M_X$. Then $$u_0=w_{1,0}w_{1,1}\cdots w_{1,i}u_{i+1}w_{2,i}\cdots w_{2,0}$$ while $|u_{i+1}|> m$ and $u_0,u_{i+1}\in \mathcal{B}(X)$, contradicting the assumption for $m$.
    \end{proof}

    Then we have that $|u_k|> m$ and $u_k\in\mathcal{C}(X)$. Every $u_i$ is a word in $\mathcal{B}(X)$ for $0\le i\le k$, by (\ref{form}) and the assumption for $m$, either $|w_{1,0}w_{1,1}\cdots w_{1,i-1}|\le M_X$ or $|w_{1,0}w_{1,1}\cdots w_{1,i-1}|> 6M_X$. Since $|w_{1,j}|\le M_X$ for every $0\le j\le k$, if $|w_{1,0}w_{1,1}\cdots w_{1,k-1}|> 6M_X$, then there is $0\le j\le k$ such that $M_X<|w_{1,0}w_{1,1}\cdots w_{1,j-1}|\le 6M_X$, a contradiction. We get that $|w_{1,0}w_{1,1}\cdots w_{1,k-1}|\le M_X$. By a similar argument we also have that $|w_{2,k-1}w_{2,k-2}\cdots w_{2,0}|\le M_X$. Then by (\ref{form}), the statement of the lemma is true for $u$. By the arbitrariness of $u$, we can take $N=m+6M_X$, then the lemma is true.

    By Theorem \ref{lemma1}, for every $n>0$, there is $u\in\mathcal{B}(X)$ such that $|u|\ge n+N+2M_X$. Take $w_1,w_2\in\{0,1\}^{\le M_X}$ and $v\in \mathcal{C}(X)$ such that $u=w_1vw_2$, then $|v|\ge n+N\ge n$. 
\end{proof}

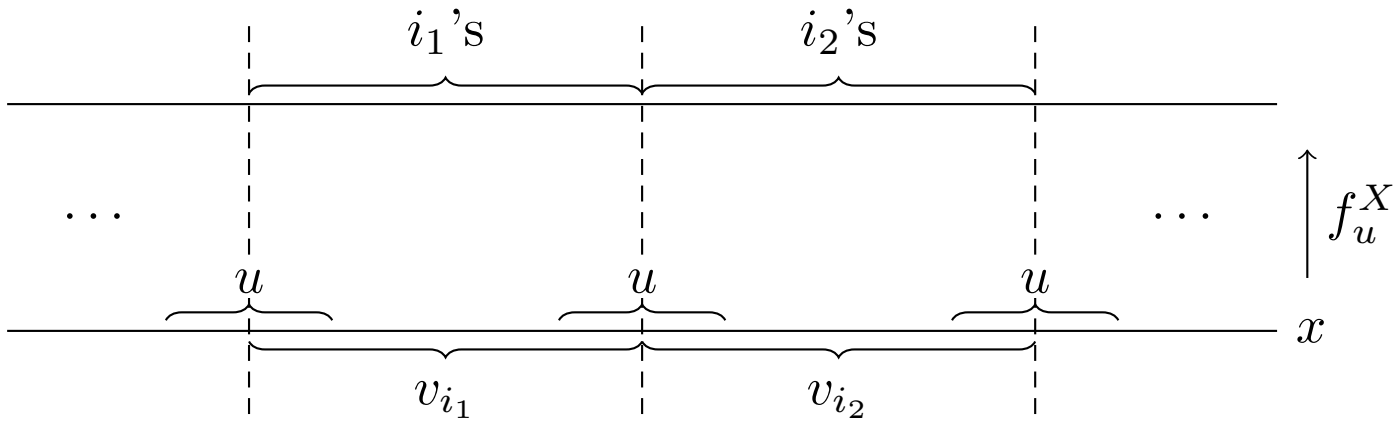
\begin{figure}[htbp]
  \centering
  \begin{tikzpicture}[decoration={brace,amplitude=3pt}]
    \draw (-1.6,1.5) -- (6.8,1.5);
    \draw (-1.6,0) -- (6.8,0) node[right] {$x$};
    \draw[->] (7,0.35) -- node[right] {$f_u^X$} (7,1.2);

    \foreach \a in {-1,6.2}
      \node at (\a,0.75) {$\cdots$};

    \foreach \a in {0,2.6,5.2} {
      \draw[densely dashed] (\a,-0.55) -- (\a,2.05);
      \draw[decorate] ({\a-0.55},0.07) --
        node[above=4pt,fill=white,inner sep=1pt] {$u$}
        ({\a+0.55},0.07);
    }

    \foreach \a/\b/\n in {0/2.6/1,2.6/5.2/2} {
      \draw[decorate] (\a,1.57) -- node[above=4pt] {$i_{\n}$'s} (\b,1.57);
      \draw[decorate] (\b,-0.07) -- node[below=4pt] {$v_{i_{\n}}$} (\a,-0.07);
    }
  \end{tikzpicture}
  \caption{$V^X_u$ and $f^X_u$}
\end{figure}

For $(X,S)\in {\mathtt A}_{F}$ and $u\in\mathcal{C}(X)$, take $x\in X$ and let 

\begin{equation}\label{V_u}
    V^X_u=\{x[k_1,k_2):\,k_1-\lfloor\frac{|u|}{2}\rfloor\;{\rm and}\;k_2-\lfloor\frac{|u|}{2}\rfloor\; {\rm are\;consecutive\;occurrences\;of}\;u\;{\rm in}\;x\}.    
\end{equation}
    
\begin{lemma}\label{notation}
    For $(X,S)\in {\mathtt A}_{F}$, $x\in X$ and $u\in\mathcal{C}(X)$, the set $V^X_u$ is finite and independent of the choice of $x$.
\end{lemma}

\begin{proof}
  By (3) of Fact \ref{folklore}, there is $n\in\mathbb{N}$ such that for every $v\in\mathcal{L}(X)$ with the length at least $n$, $u$ is a subword of $v$. For $w\in V^X_u$, suppose that $|w|\ge 3n$. Let $x[k_1,k_2)=w$ such that $k_1-\lfloor\frac{|u|}{2}\rfloor$ and $k_2-\lfloor\frac{|u|}{2}\rfloor$ are consecutive occurrences of $u$ in $x$. Since $x[n+k_1-\lfloor\frac{|u|}{2}\rfloor,2n+k_1-\lfloor\frac{|u|}{2}\rfloor)\in\mathcal{L}(X)$ has the length $n$, we have that $u$ is a subword of $x[n+k_1-\lfloor\frac{|u|}{2}\rfloor,2n+k_1-\lfloor\frac{|u|}{2}\rfloor)$. In particular there is an occurrence $k'\in [n+k_1-\lfloor\frac{|u|}{2}\rfloor,2n+k_1-\lfloor\frac{|u|}{2}\rfloor)$ of $u$ in $x$. By the assumption that $|w|\ge 3n$, $k'$ is between $k_1-\lfloor\frac{|u|}{2}\rfloor$ and $k_2-\lfloor\frac{|u|}{2}\rfloor$, contradicting the fact that $k_1-\lfloor\frac{|u|}{2}\rfloor$ and $k_2-\lfloor\frac{|u|}{2}\rfloor$ are consecutive occurrences of $u$ in $x$. So for every $w\in V^X_u$, we have that $|w|\le 3n$. Thus, $V^X_u$ is finite.

  Denote $u[0,\lfloor\frac{|u|}{2}\rfloor)$ by $u_1$, denote $u[\lfloor\frac{|u|}{2}\rfloor,|u|)$ by $u_2$. 

\vskip 8pt

\noindent{\bf Claim:} For a word $w\in \mathcal{L}(X)$, the following are equivalent:
\begin{enumerate}
    \item $w\in V^X_u$.
    \item The word $u_1wu_2\in \mathcal{L}(X)$, and for every $0\le k\le |w|$, $(u_1wu_2)[k,k+|u|)=u$ if and only if $k=0$ or $k=|w|$.
\end{enumerate}
 \begin{proof}
     "(1)$\Rightarrow$(2)" Let $x[k_1,k_2)=w$ such that $k_1-\lfloor\frac{|u|}{2}\rfloor$ and $k_2-\lfloor\frac{|u|}{2}\rfloor$ are consecutive occurrences of $u$ in $x$. Note that $x[k_1-\lfloor\frac{|u|}{2}\rfloor, k_2+|u|-\lfloor\frac{|u|}{2}\rfloor)=u_1wu_2$, so $u_1wu_2\in\mathcal{L}(X)$. By the assumption, for every $0\le k\le |w|$, $k_1-\lfloor\frac{|u|}{2}\rfloor+k$ is an occurrence of $u$ in $x$ if and only if $k=0$ or $k=|w|$. In other words, for every $0\le k\le |w|$, $(u_1wu_2)[k,k+|u|)=u$ if and only if $k=0$ or $k=|w|$.

     "(2)$\Rightarrow$(1)" Since $u_1wu_2\in\mathcal{L}(X)$, by the minimality of $(X,S)$, there is $k_0$ such that $x[k_0,k_0+|w|+|u|)=u_1wu_2$. By the statement of (2), $k_0$ and $k_0+|w|$ are consecutive occurrences of $u$ in $x$, so $w=x[k_0+\lfloor\frac{|u|}{2}\rfloor,k_0+\lfloor\frac{|u|}{2}\rfloor+|w|)$ is a member of $V^X_u$.
 \end{proof}

 The item (2) of the Claim is independent of $x$, so $V^X_u$ is independent of the choice of $x$.
\end{proof} 

 Denote the cardinality of $V^X_u$ by $t^X_u$. Let $(v_i)_{0\le i<t^X_u}$ enumerate $V^X_u$ without repeating. For $y\in X$, let $f^X_u(y)\in \{i\in\mathbb{N}:0\le i<t^X_u\}^\mathbb{Z}$ be such that 
\begin{enumerate}
    \item[\textbullet] $f^X_u(y)(k)=i$ if and only if there are $k_1\le k<k_2$ such that $y[k_1,k_2)=v_i$ where $k_1-\lfloor\frac{|u|}{2}\rfloor$ and $k_2-\lfloor\frac{|u|}{2}\rfloor$ are consecutive occurrences of $u$ in $y$.
\end{enumerate}

\begin{lemma}\label{map}
    For $(X,S)\in {\mathtt A}_{F}$ and $u\in\mathcal{C}(X)$, the map $f^X_u$ is a continuous injection from $X$ to $\{i\in\mathbb{N}:0\le i<t^X_u\}^\mathbb{Z}$ such that $S\circ f^X_u=f^X_u\circ S$ where $S$ is always the left shift action. 
\end{lemma}

\begin{proof}
    We first show that $f^X_u$ is well defined. For $y\in X$ and $k\in\mathbb{Z}$, if $k_1\le k<k_2$ are integers such that $k_1-\lfloor\frac{|u|}{2}\rfloor$ and $k_2-\lfloor\frac{|u|}{2}\rfloor$ are consecutive occurrences of $u$ in $y$, then $k_1$ is the largest integer $a$ such that $a\le k$ and $a-\lfloor\frac{|u|}{2}\rfloor$ is an occurrence of $u$ in $y$. By the minimality of $X$, there is some $a\le k$ such that $a-\lfloor\frac{|u|}{2}\rfloor$ is an occurrence of $u$ in $y$. Then $k_1$ is uniquely determined by $y$ and $k$, and the same holds to $k_2$. By Lemma \ref{notation}, $y[k_1,k_2)\in V^X_u$, so $f^X_u$ is well defined. If $a$ is the largest integer such that $a-\lfloor\frac{|u|}{2}\rfloor$ is an occurrence of $u$ in $y$ and $a\le k$, then $a-1$ is the largest integer such that  $a-1-\lfloor\frac{|u|}{2}\rfloor$ is an occurrence of $u$ in $S(y)$ and $a-1\le k-1$. It is similar to the least integer $b$ such that $b-\lfloor\frac{|u|}{2}\rfloor$ is an occurrence of $u$ in $y$ and $b>k$. We have that $y[a,b)=S(y)[a-1,b-1)$, so $S\circ f^X_u=f^X_u\circ S$.

    For $y_1,y_2\in X$ and $k\in\mathbb{Z}$, suppose that $k_1\le k<k_2$ are integers such that $k_1-\lfloor\frac{|u|}{2}\rfloor$ and $k_2-\lfloor\frac{|u|}{2}\rfloor$ are consecutive occurrences of $u$ in $y_1$. Then if $$y_2[k_1-\lfloor\frac{|u|}{2}\rfloor, k_2-\lfloor\frac{|u|}{2}\rfloor+|u|)=y_1[k_1-\lfloor\frac{|u|}{2}\rfloor, k_2-\lfloor\frac{|u|}{2}\rfloor+|u|),$$ by the definition of $f^X_u$ we have that $f^X_u(y_1)(k)=f^X_u(y_2)(k)$. By the arbitrariness of $y_1,y_2$ and $k$, $f^X_u$ is continuous.

    Given $y\in X$, to show that $f^X_u$ is an injection, we just need to show we can uniquely recover $y$ by $f^X_u(y)$. For every $w\in V^X_u$, since $X$ is an infinite minimal subshift, there is $m\in\mathbb{N}$ such that the concatenation of $m$ copies of $w$, denoted by $w^m$, is not in $\mathcal{L}(X)$. As a result, for every $0\le i<t^X_u$, there is $m'$ such that for every $k\in\mathbb{Z}$, there is $k-m'\le k'<k$ such that $f^X_u(y)(k')\ne i$. Then for every $k\in \mathbb{Z}$, there is $k'<k$ such that $f^X_u(y)(k')\ne f^X_u(y)(k)$. Let $f^X_u(y)(k)=j$ and $k_0$ be the maximal integer such that $f^X_u(y)(k_0)\ne f^X_u(y)(k)$ and $k_0<k$. Let $r=(k-k_0-1)\,{\rm mod}\, |v_j|$, then $y(k)=v_j(r)$. So $y$ can be uniquely recovered by $f^X_u(y)$, the map is an injection. 
\end{proof}
By Lemma \ref{map}, let $Z^X_u=f^X_u(X)$, then $f^X_u$ is a conjugacy map from $(X,S)$ to $(Z^X_u,S)$. For $\sigma\in{\rm Sym}\{i\in\mathbb{N}:0\le i<t^X_u\}$ and $z\in \{i\in\mathbb{N}:0\le i<t^X_u\}^\mathbb{Z}$, define $\sigma\cdot z\in\{i\in\mathbb{N}:0\le i<t^X_u\}^\mathbb{Z}$ to be the unique element such that $(\sigma\cdot z)(k)=\sigma(z(k))$ for every $k\in\mathbb{Z}$. Define 
\begin{equation}\label{TX}
    T^X_u=\{\sigma\cdot Z^X_u:\sigma\in{\rm Sym}\{i\in\mathbb{N}:0\le i<t^X_u\}\}.
\end{equation}

Then $T^X_u$ is a finite set of compact subsets of $\mathbb{N}^\mathbb{Z}$. Every element in $T^X_u$ is a subshift conjugate to $(X,S)$. The set $T^X_u$ is independent of the enumeration $(v_i)_{0\le i<t^X_u}$.

Let $n^X_u={\rm min}_{v\in V^X_u}|v|$, then we have the next lemma.

\begin{lemma}\label{n_u}
    For every $(X,S)\in\mathtt{A}_F$ and $n\in\mathbb{N}$, there is $m>0$ such that for every $u\in\mathcal{C}(X)$ with the length at least $m$, we have that $n^X_u>n$.
\end{lemma}

\begin{proof}
    For every nonempty $w\in\{0,1\}^{\le n}$, since $X$ is an infinite minimal subshift, there is $p_w\in\mathbb{N}^+$ such that $w^{p_w}\notin\mathcal{L}(X)$. Take $m\in\mathbb{N}$ such that $m>|w|\times p_w$ for every nonempty $w\in\{0,1\}^{\le n}$. Then for every $u\in\mathcal{C}(X)$ such that $|u|\ge 2m$, there is $w'\in V^X_u$ with length $n^X_u$. If $n^X_u\ge |u|$ then we are done. So we only need to consider the case that $n^X_u<|u|$. Denote $u[0,\lfloor\frac{|u|}{2}\rfloor)$ by $u_1$ and denote $u[\lfloor\frac{|u|}{2}\rfloor,|u|)$ by $u_2$, then $u$ is both a prefix and a suffix of $u_1w'u_2\in\mathcal{L}(X)$. Let $v=(u_1w'u_2)[0,|w'|)$. Since $|w'|\le |u|$, we have that $u[|w'|,|u|)=u[0,|u|-|w'|)$ and $v^{p}$ is a prefix of $u_1w'u_2$ where $p=\lfloor\frac{|u|}{|w'|}\rfloor$. In particular, $v^{p}\in\mathcal{L}(X)$. By $|w'|=n^X_u<|u|$, we get that $|w'|\times p\ge |u|/2\ge m$. Then we get that $v\notin \{0,1\}^{\le n}$, in other words, $|w'|=|v|=n^X_u>n$.
\end{proof}

\begin{theorem}\label{hyperfinite}
The conjugacy relation on ${\mathtt A}_{F}$ is Borel reducible to $E_0$.
\end{theorem}

\begin{proof}
By Curtis–Hedlund–Lyndon's classical theorem \cite{Hedlund}, the conjugacy relation on subshifts is a countable Borel equivalence relation. By Theorem \ref{E_1}, we just need to show that the conjugacy relation on ${\mathtt A}_{F}$ is Borel reducible to $E_1$ on some uncountable Polish space.

For $(X,S)\in \mathtt{A}_F$, let $$\Phi(X,S)=(\{T^X_u:u\in\mathcal{C}(X), n^X_u=n\})_{n\in\mathbb{N}}.$$ By Lemma \ref{n_u}, the set $\{u\in\mathcal{C}(X): n^X_u=n\}$ is finite for every $n\in\mathbb{N}$. Then $\Phi(X,S)$ is a sequence in $K(K(K(\mathbb{N}^\mathbb{Z})))$. It is tedious but straightforward to show that $\Phi$ is a Borel map. Next we show that $\Phi$ is a reduction map from the conjugacy relation on $\mathtt{A}_F$ to $E_1(K(K(K(\mathbb{N}^\mathbb{Z}))))$.

For $(X,S),\;(Y,S)\in\mathtt{A}_F$, suppose that $\Phi(X,S)E_1\Phi(Y,S)$. We have a natural number $N>0$ such that for every $n>N$, $$\{T^X_u:u\in\mathcal{C}(X), n^X_u=n\}=\{T^Y_v:v\in\mathcal{C}(Y), n^Y_v=n\}.$$ By Lemma \ref{n_u} and Lemma \ref{Infinite CX}, there is $u\in\mathcal{C}(X)$ such that $n^X_u>N$. Then we can take $v\in\mathcal{C}(Y)$ such that $T^X_u=T^Y_v$. Recall that by Lemma \ref{map} $T^X_u$ is a nonempty set of subshifts conjugate to $(X,S)$, and $T^Y_v$ is a nonempty set of subshifts conjugate to $(Y,S)$. By $T^X_u=T^Y_v$, we get that $(X,S)$ and $(Y,S)$ are conjugate.

On the other hand, suppose that $(X,S)$ is conjugate to $(Y,S)$. Let $f$ be a conjugacy map from $(X,S)$ to $(Y,S)$. Take $d>0$ such that $f$ has a block code $C_f:\{0,1\}^{2d+1}\to\{0,1\}$ with the width $d$, $f^{-1}$ also has a block code $C_{f^{-1}}:\{0,1\}^{2d+1}\to\{0,1\}$ with the width $d$. By Lemma \ref{center}, there is an integer $N_1>0$ such that for every $u_1, u_2\in\mathcal{B}(X)$, if $|u_1|,|u_2|\ge N_1$ and there are $r_1,r_2\in\{0,1\}^*$ such that $r_1u_2r_2=u_1$, then either $|r_1|\le M_X$ or $|r_1|>4d+2M_Y$, and either $|r_2|\le M_X$ or $|r_2|>4d+2M_Y$. By Lemma \ref{Infinite CX}, there is an integer $N_2>0$ such that for every $v'\in\mathcal{B}(Y)$ with the length at least $N_2$, there are $r_1,r_2\in\{0,1\}^{\le M_Y}$ and $v\in \mathcal{C}(Y)$, $v'=r_1vr_2$. For $u\in \mathcal{C}(X)$ such that $|u|>N_1+N_2+20d+20M_Y$ and $x\in X$, denote $f(x)$ by $y$. Let 
$$D=\{k\in\mathbb{Z}:k \;{\rm is\; an\; occurrence \;of\;}u\;{\rm in\;}x\}.$$
Then by the assumptions of $C_f$ and $d$, for every $k_1,k_2\in D$, $$y[k_1+d,k_1+|u|-d)=y[k_2+d,k_2+|u|-d).$$ Let $a_1$ be the largest natural number such that $$y[k_1+d-a_1,k_1+d)=y[k_2+d-a_1,k_2+d)$$ for every $k_1,k_2\in D$. Since $u\in \mathcal{C}(X)\subset\mathcal{B}(X)$, there are $k_0,k'_0\in D$ such that $x(k_0-1)\ne x(k_0'-1)$. By the assumptions of $C_{f^{-1}}$ and $d$ we have that $$y[k_0-1-d,k_0+d)\ne y[k_0'-1-d,k_0'+d).$$ So we have that $0\le a_1\le 2d$. Similarly, we can get a natural number $0\le a_2\le 2d$ which is the largest natural number such that $$y[k_1+|u|-d,k_1+|u|-d+a_2)=y[k_2+|u|-d,k_2+|u|-d+a_2)$$ for every $k_1,k_2\in D$. Denote $y[k+d-a_1,k+|u|-d+a_2)$ by $v'$ where $k\in D$, then $v'$ is independent of the choice of $k$. By the definition of $a_1$, there are two positions $k,k'\in D$ such that $y[k+d-a_1-1,k+|u|-d+a_2)=0v'$ and $y[k'+d-a_1-1,k'+|u|-d+a_2)=1v'$. In particular $0v',1v'\in\mathcal{L}(Y)$. Similarly, we can also that $v'0,v'1\in\mathcal{L}(Y)$, so we have that $v'\in\mathcal{B}(Y)$. By the assumption that $|u|>N_1+N_2+20d+20M_Y$, the length of $v'$ is greater than $N_2$, so we have $w_1,w_2\in\{0,1\}^{\le M_Y}$ and $v\in\mathcal{C}(Y)$ such that $v'=w_1vw_2$. Denote $|w_1|+d-a_1$ by $t$ and denote $a_2-|w_2|-d$ by $t'$.\\

\noindent {\bf Claim}: $\{k\in\mathbb{Z}:k\;{\rm is\; an\; occurrence \;of\;}v\;{\rm in\;}y\}=D+t.$

\begin{proof}
    For every integer $k\in D$, by the analysis in the last paragraph, we have that $k+d-a_1$ is an occurrence of $v'$ in $y$. Recall that $t=|w_1|+d-a_1$ and $v'=w_1vw_2$, then $k+t$ is an occurrence of $v$ in $y$. So we have that $\{k\in\mathbb{Z}:k\;{\rm is\; an\; occurrence \;of\;}v\;{\rm in\;}y\}\supset D+t$. 
    
    For an occurrence $l$ of $v$ in $y$, if we take $l'\in D$, since $l'+t$ is an occurrence of $v$ in $y$, we have that $y[l,l+|v|)=y[l'+t,l'+t+|v|)$. By the assumptions of $C_{f^{-1}}$ and $d$, we have that $$x[l+d,l+|v|-d)=x[l'+t+d,l'+t+|v|-d)=u[t+d, t+|v|-d),$$ where the second equality is by the fact that $l'\in D$. Note that $$t+|v|-d=|w_1|+d-a_1+|u|-2d+a_1+a_2-|w_1|-|w_2|-d=|u|+t'-d.$$ Since $0\le a_2\le 2d$, we have that $t'-d\le-|w_2|\le0$. By $0\le a_1,a_2\le 2d$, we have that $2d+M_Y\ge t+d\ge 0$ and $2d+M_Y\ge d-t'\ge 0$. By $|u|>N_1+N_2+20d+20M_Y$, we have that $$t+d< |u|-d+t'= t+|v|-d$$ and $|u[t+d, t+|v|-d)|\ge N_1+N_2+18M_Y+16d$.

To prove that $l-t$ is an occurrence of $u$ in $x$, we just need to show that 
\begin{equation}\label{left}
    x[l-t, l+d)= u[0,t+d)
\end{equation}
 and 
\begin{equation}\label{right}
    x[l-d+|v|, l-t+|u|)= u[t+|v|-d,|u|).
\end{equation} 
  Let $s_1$ be the maximal common suffix of $x[l-t, l+d)$ and $u[0,t+d)$, and let $s_2$ be the maximal common prefix of $x[l-d+|v|, l-t+|u|) $ and $ u[t+|v|-d,|u|)$. Denote $s_1u[t+d, t+|v|-d)s_2$ by $s'$. If $s_1=u[0,t+d)$, then $s'$ is a prefix of $u$. By the fact that $u\in\mathcal{C}(X)$, we have that $0s',1s'\in\mathcal{L}(X)$. If $s_1\ne u[0,t+d)$, then $$x[l+d-|s_1|,l-d+|v|+|s_2|)=u[t+d-|s_1|,t+|v|-d+|s_2|)=s'$$ and $x(l+d-|s_1|-1)\ne u(t+d-|s_1|-1)$. Since $X$ is a $\{0,1\}$-subshift, $x\in X$, $u\in\mathcal{L}(X)$, we have that $0s',1s'\in\mathcal{L}(X)$. It's similar to prove that $s'0,s'1\in\mathcal{L}(X)$, so $s'\in \mathcal{B}(X)$. Denote $u[0,t+d-|s_1|)$ by $r_1$ and denote $u[t+|v|-d+|s_2|,|u|)$ by $r_2$. We have that $r_1s'r_2=u$ and $|s'|\ge |u[t+d,t+|v|-d)|>N_1$, and we have that $|r_1|\le t+d\le 2d+M_Y$, $|r_2|\le d-t'\le 2d+M_Y$. By the assumption for $N_1$, we get that $|r_1|,|r_2|\le M_X$. Since $u\in \mathcal{C}(X)$, we have that $r_1$ and $r_2$ are empty words, so $s'=u$. Thus (\ref{left}) and (\ref{right}) hold, the proof of the claim are done.
    
\end{proof}

\begin{figure}[htbp]
  \centering
  \begin{tikzpicture}[font=\small,decoration={brace,amplitude=3pt}]
    \draw (-0.8,2) -- (9.6,2) node[right] (x) {$x$};
    \draw (-0.8,0) -- (9.6,0) node[right] (y) {$y$};
    \draw[->] (x.south) -- (y.north);

    \foreach \s in {0,5.1} {
      \begin{scope}[xshift=\s cm]
        \draw (0.65,2) -- (0,0);
        \draw (3.05,2) -- (3.7,0);
        \draw[decorate] (0.65,1.94) -- node[below=3pt] {$r_1$} (0,1.94);
        \draw[decorate] (3.7,1.94) -- node[below=3pt] {$r_2$} (3.05,1.94);
        \draw[decorate] (3.7,-0.07) -- node[below=4pt] {$v$} (0,-0.07);
      \end{scope}
    }

    \draw (0,2) node[above left] {$\ell'$}
  -- (0.65,0) node[above right,font=\scriptsize,inner sep=1pt] {$\ell'+d$};

\draw (3.7,2) node[above right] {$\ell'+|u|$}
  -- (3.05,0) node[above left,font=\scriptsize,inner sep=1pt] {$\ell'+|u|-d$};
    \draw[decorate] (0,2.07) -- node[above=4pt] {$u$} (3.7,2.07);
    \node[above] at (5.1,2) {$\ell$};
  \end{tikzpicture}
  \caption{}
\end{figure}

By the Claim, for every integer $k$, $k-\lfloor\frac{|u|}{2}\rfloor$ is an occurrence of $u$ in $x$ if and only if $(k+\lfloor\frac{|v|}{2}\rfloor-\lfloor\frac{|u|}{2}\rfloor+t)-\lfloor\frac{|v|}{2}\rfloor$ is an occurrence of $v$ in $y$. Denote $\lfloor\frac{|v|}{2}\rfloor-\lfloor\frac{|u|}{2}\rfloor+t$ by $t_0$. Since $|t|=||w_1|+d-a_1|\le d+M_Y$, $|t'|=|a_2-|w_2|-d|\le d+M_Y$, $||u|-|v||\le |t|+|t'|\le 2d+2M_Y$, we obtain that $|t_0|\le 2d+2M_Y$. 

For consecutive occurrences $k_1,k_2$ of $u$ in $x$ and consecutive occurrences $l_1,l_2$ of $u$ in $x$, if 
\begin{equation}\label{X}
  x[k_1+\lfloor\frac{|u|}{2}\rfloor,k_2+\lfloor\frac{|u|}{2}\rfloor)=x[l_1+\lfloor\frac{|u|}{2}\rfloor,l_2+\lfloor\frac{|u|}{2}\rfloor),  
\end{equation}
then we have that $$x[k_1,k_2+|u|)=x[l_1,l_2+|u|).$$
Since $f$ has the block code $C_f$ with the width $d$, by $|u|\ge 20d+20 M_Y$ and $|t_0|\le 2d+2M_Y$, we get that \begin{equation}\label{Y}
  y[k_1+\lfloor\frac{|u|}{2}\rfloor+t_0,k_2+\lfloor\frac{|u|}{2}\rfloor+t_0)=y[l_1+\lfloor\frac{|u|}{2}\rfloor+t_0,l_2+\lfloor\frac{|u|}{2}\rfloor+t_0).  
\end{equation}

Similarly, we have that (\ref{Y}) implies (\ref{X}). Enumerate $V^X_u$ as $(v_i)_{0\le i<t^X_u}$ without repeating. If there are consecutive occurrences $k_1,k_2$ of $u$ in $x$ satisfying that $x[k_1+\lfloor\frac{|u|}{2}\rfloor,k_2+\lfloor\frac{|u|}{2}\rfloor)=v_i$, define $v'_i$ to be $y[k_1+\lfloor\frac{|u|}{2}\rfloor+t_0,k_2+\lfloor\frac{|u|}{2}\rfloor+t_0)$. Since (\ref{X}) and (\ref{Y}) are equivalent, we get that $(v'_i)_{0\le i<t^X_u}$ is a well defined enumeration of $V^Y_v$. In particular, $t^X_u=t^Y_v$. Then $f^X_u(x)=S^{t_0}f^Y_v(y)$. By the minimality of $Z^X_u$ and $Z^Y_v$, we get that $Z^X_u=Z^Y_v$.

Then we have that $T^X_u=T^Y_v$ and automatically we have that $n^X_u=n^Y_v$. By Lemma \ref{n_u}, when $n^X_u$ is large enough, we have that $|u|\ge N_1+N_2+20d+20 M_Y$. As a result, when $n\in\mathbb{N}$ is large enough, we have that $$\{T^X_u:u\in\mathcal{C}(X), n^X_u=n\}\subset \{T^Y_v:v\in\mathcal{C}(Y), n^Y_v=n\}.$$ Similarly, when $n\in\mathbb{N}$ is large enough, we have that $$\{T^X_u:u\in\mathcal{C}(X), n^X_u=n\}\supset \{T^Y_v:v\in\mathcal{C}(Y), n^Y_v=n\}.$$ Then $$\{T^X_u:u\in\mathcal{C}(X), n^X_u=n\}= \{T^Y_v:v\in\mathcal{C}(Y), n^Y_v=n\}$$ when $n\in\mathbb{N}$ is large enough.

\end{proof}

\section{Applications on finite rank case}

By Theorem \ref{hyperfinite} and Lemma \ref{finite}, the conjugacy relation on minimal infinite $\{0,1\}$-subshifts with finite topological rank is hyperfinite. In fact, the result is still true for minimal subshifts on general alphabets with finite topological rank.

\begin{theorem}\label{shift}
    The conjugacy relation on minimal subshifts with finite topological rank is Borel bireducible with $E_0$.
\end{theorem}

\begin{proof}
    By \cite[Theorem 6.9]{GL}, every minimal subshift with finite topological rank is conjugate to a $\{0,1\}$-subshift. There are only countably many finite subshifts. Then by Theorem \ref{hyperfinite} and Lemma \ref{finite}, the conjugacy relation on minimal subshifts with finite topological rank is Borel reducible to $E_0$.

    By \cite[Proposition 5.12]{GLPS}, $E_0$ is Borel reducible to the conjugacy relation on  minimal subshifts with finite topological rank.
\end{proof}

\begin{corollary}
    The conjugacy relation on minimal Cantor systems with finite topological rank is Borel bireducible with $E_0$.
\end{corollary}

\begin{proof}
    By \cite{DM}, a minimal Cantor system with finite topological rank is conjugate to either an odometer or a subshift. The conjugacy relation on odometers is smooth, so by Theorem \ref{shift} the conjugacy relation on minimal Cantor systems with finite topological rank is Borel bireducible with $E_0$.
\end{proof}

For topological dynamical systems, we also have some other equivalence relations. Given topological dynamical systems $(X_1,T_1)$ and $(X_2,T_2)$, note that $T_1^{-1}$ is also a homeomorphism on $X_1$. We say $(X_1,T_1)$ is {\bf flip conjugate} to $(X_2,T_2)$ if $(X_1,T_1)$ is conjugate to $(X_2,T_2)$ or $(X_1,T_1^{-1})$ is conjugate to $(X_2,T_2)$.

For topological dynamical systems $(X_1,T_1)$ and $(X_2,T_2)$, a {\bf factor map} from $(X_1,T_1)$ to $(X_2,T_2)$ is a continuous surjection $f$ from $X_1$ to $X_2$ such that $f\circ T_1=T_2\circ f$. The system $(X_2,T_2)$ is a {\bf factor} of $(X_1,T_1)$ if there is a factor map from $(X_1,T_1)$ to $(X_2,T_2)$. Two systems $(X_1,T_1)$ and $(X_2,T_2)$ are said to have the {\bf bi-factor relation} if $(X_2,T_2)$ is a factor of $(X_1,T_1)$ and $(X_1,T_1)$ is a factor of $(X_2,T_2)$.
 
\begin{theorem}
    The flip conjugacy relation and the bi-factor relation on minimal subshifts with finite topological rank are Borel bireducible with $E_0$.
\end{theorem}

\begin{proof}
For any two systems $(X_1,T_1)$ and $(X_2,T_2)$, if $(X_1,T_1)$ and $(X_2,T_2)$ are conjugate, then $(X_1,T_1)$ and $(X_2,T_2)$ are flip conjugate and have the bi-factor relation.

  Every equivalence class of the flip conjugacy relation on minimal subshifts with finite topological rank contains at most 2 different equivalence classes of the conjugacy relation on minimal subshifts with finite topological rank. By \cite[Theorem 1.7]{Espinoza_1}, every equivalence class of the bi-factor relation on minimal subshifts with finite topological rank contains finitely many different equivalence classes of the conjugacy relation on minimal subshifts with finite topological rank. By \cite[Proposition 1.3]{JKL}, the flip conjugacy relation and the bi-factor relation on minimal subshifts with finite topological rank are Borel reducible to $E_0$.

    By \cite[Proposition 5.12]{GLPS}, $E_0$ is Borel reducible to the flip conjugacy relation and the bi-factor relation on minimal subshifts with finite topological rank.
\end{proof}

\end{document}